\documentclass[10pt,leqno]{amsart}
\usepackage{amsmath,amssymb,mathtools}
\usepackage{microtype,tikz,float}
\usepackage[hidelinks,bookmarksnumbered=true,
  pdftitle={Closed Lp intervals for the Bergman projection on Reinhardt domains},
  pdfauthor={Yunus E. Zeytuncu}]{hyperref}
\newtheorem{theorem}{Theorem}[section]
\newtheorem{lemma}[theorem]{Lemma}
\theoremstyle{remark}
\newtheorem{remark}[theorem]{Remark}
\numberwithin{equation}{section}
\newcommand{\D}{\mathbb D}
\newcommand{\C}{\mathbb C}
\newcommand{\B}{\mathbf B}
\newcommand{\radim}{\mathcal R}

\newcommand{\dA}{\,dA}
\newcommand{\dV}{\,dV}
\newcommand{\punct}{\D^*}
\newcommand{\norm}[1]{\lVert #1\rVert}
\newcommand{\doi}[2]{\href{https://doi.org/#1}{#2}}
\newcommand{\ax}[1]{\href{https://arxiv.org/abs/#1}{arXiv:#1}}
\definecolor{ink}{RGB}{25,58,76}
\definecolor{wash}{RGB}{201,218,225}
\definecolor{copper}{RGB}{157,62,18}
\definecolor{apricot}{RGB}{243,182,132}
\tikzset{edge/.style={draw=ink,line width=.68pt,line join=round},
  axis/.style={->,thin},guide/.style={black!60,densely dashed,line width=.4pt},
  ridge/.style={draw=copper,line width=.57pt,line join=round}}
\newcommand{\originmark}{\draw[ink,fill=white,line width=.55pt] (0,0) circle[radius=1.12pt];}
\newcommand{\radialaxes}[1][t]{%
 \draw[axis] (0,0)--(1.105,0) node[right,inner sep=1pt]{\(r\)};
 \draw[axis] (0,0)--(0,1.105) node[above,inner sep=1pt]{\(#1\)};
 \node[below left,inner sep=1.4pt] at (0,0){\(0\)};
 \draw (1,0)--(1,-.022) node[below,inner sep=1.6pt]{\(1\)};
 \draw (0,1)--(-.022,1) node[left,inner sep=1.6pt]{\(1\)};}
\allowdisplaybreaks[1]
\begin{document}
\title[Closed \(L^p\) intervals on Reinhardt domains]
  {Closed \(L^p\) intervals for the Bergman projection\\
   on Reinhardt domains}
\author{Yunus E. Zeytuncu}
\date{December 29, 2026}

\begin{abstract}
\emergencystretch=2em
For each \(2<q<4\) we construct a bounded Reinhardt domain
in~\(\C^2\) whose Bergman projection acts boundedly on \(L^p\)
precisely when \mbox{\(q/(q-1)\le p\le q\)}. We also show that
an arbitrarily small outward perturbation of the boundary of
one such domain can reduce the \(L^p\)-boundedness range
to~\(\{2\}\).
\end{abstract}
\maketitle

\section{Introduction}

On a bounded domain \(\Omega\subset\C^n\) write
\(A^p(\Omega)=L^p(\Omega,dV)\cap\mathcal O(\Omega)\), where
\(dV\) is Lebesgue measure. Let \(\B_\Omega\) be the orthogonal
projection of \(L^2(\Omega)\) onto \(A^2(\Omega)\). Denote by
\(I_\Omega\) the set of \(1<p<\infty\) for which
\begin{equation}\label{eq:estimate}
 \norm{\B_\Omega f}_{L^p(\Omega)}
 \le C_{p,\Omega}\norm{f}_{L^p(\Omega)}
 \qquad(f\in L^2(\Omega)\cap L^p(\Omega)).
\end{equation}
We call the interval \(I_\Omega\) the \emph{\(L^p\)-boundedness range}
of the Bergman projection on~\(\Omega\). By interpolation and duality,
it contains \(2\) and is invariant under \(p\mapsto p'=p/(p-1)\).

How much can we tell about \(I_\Omega\) from the monomials that
belong to \(A^p(\Omega)\)? We exhibit three bounded Reinhardt
domains in \(\C^2\) with exactly the same Laurent monomials in
\(A^p\) for each \(1\le p<\infty\). However, their \(L^p\)-boundedness
intervals are \((4/3,4)\), \([3/2,3]\) and \(\{2\}\).

In Question~(4) of the survey paper \cite[\S5]{Z20}, we asked
whether \(I_\Omega\) could be a closed interval of positive length.
All the nondegenerate \(L^p\)-boundedness intervals known to us
at the time were open. For example, Phong and Stein \cite{PS77}
obtained \(I_\Omega=(1,\infty)\) on smoothly bounded strongly
pseudoconvex domains. In \cite{Z13} we presented domains with
\(L^p\)-boundedness ranges \((q',q)\) for every \(2<q<\infty\).

Our first result in the present note answers this question.
Let \(\punct=\D\setminus\{0\}\), where \(\D\) is the unit disc.
For a continuous function \(\varphi\colon[0,1]\to[0,\infty)\) vanishing at
zero and positive on \((0,1)\), put
\begin{equation}\label{eq:hartogs}
 D_\varphi=\{(z,w)\in\C^2:z\in\punct,\ |w|<\varphi(|z|)\}.
\end{equation}

We call \(\varphi\) the \emph{fibering function} of \(D_\varphi\).
The following choice of \(\varphi\) gives a closed \(L^p\)-boundedness interval.

\newpage
\begin{theorem}\label{th:main}
Let \(2<q<4\) and put
\[
 \varphi_q(r)=\max\left\{r^2,r-\frac{r^{5-q}}4\right\},
 \qquad 0\le r\le1.
\]
Then \(\varphi_q\) is strictly increasing and the domain
\(D_q=D_{\varphi_q}\) satisfies \(I_{D_q}=[q',q]\).
\end{theorem}

Let us compare the special case \(q=3\) of Theorem~\ref{th:main}
with two Hartogs triangles. For the classical Hartogs triangle
\(H_1\), given by \(\varphi(r)=r\), we obtained \(I_{H_1}=(4/3,4)\)
in joint work with Chakrabarti \cite{CZ16}. On the fat Hartogs
triangle \(H_2\), given by \(\varphi(r)=\sqrt r\), Edholm and
McNeal \cite{EM16} obtained \(I_{H_2}=(3/2,3)\).\footnote{The strong range
on bounded monomial polyhedra is also given by strict inequalities
\cite[Theorem~1.2]{BCEM22}. For restricted and weak estimates
at the lower and upper endpoints, respectively, see
\cite[Corollary~1.3]{CH25} for nontrivial monomial polyhedra
with \(m=1\) in their notation.}

For \(D_3\) we have \(I_{D_3}=[3/2,3]\). As we will see in
Section~\ref{sec:models}, \(H_1\) and \(D_3\) have the same Laurent
monomials in \(A^p\) for each \(1\le p<\infty\). Why then does
the \(L^p\) estimate on \(D_3\) stop at \(p=3\)?

The first row of Figure~\ref{fig:comparison} shows the radial images
of \(H_1\), \(D_3\) and \(H_2\). In the second row we put \(u=w/z\),
dividing each fiber radius by \(r=|z|\). For \(H_1\) the triangle
becomes a rectangle. Since \(z=0\) is excluded, the new domain
is \(\punct\times\D\). For \(H_2\) the radius \(1/\sqrt r\) tends to
infinity as \(r\) tends to zero. In Section~\ref{sec:kernel} we explain
how this change of variables introduces a weight in the \(L^p\) norm.

\begingroup
\setlength{\intextsep}{6pt}\setlength{\captionindent}{22pt}
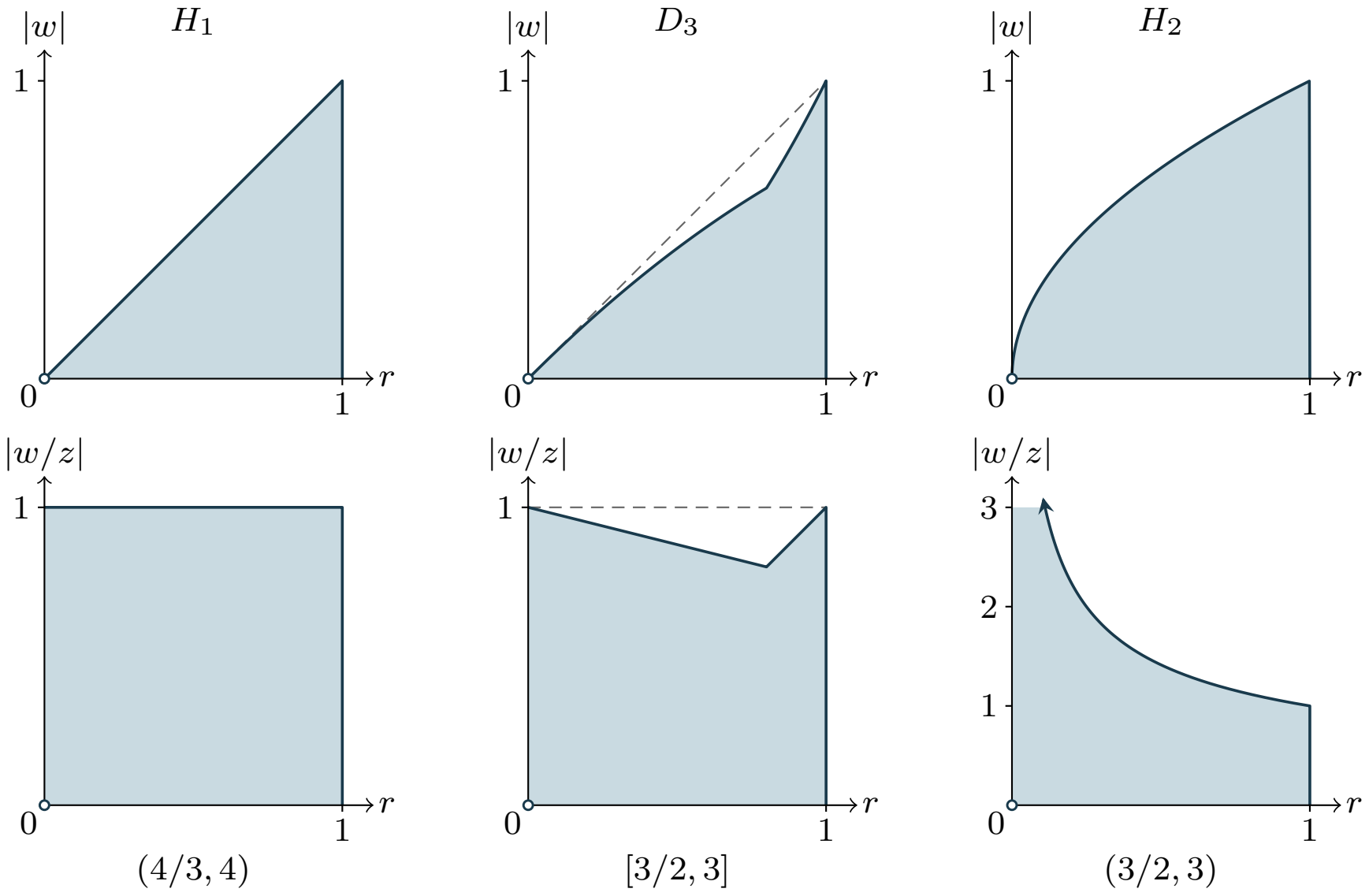
\begin{figure}[H]
\centering
\begin{tikzpicture}[x=2.50cm,y=2.50cm,font=\footnotesize]
 \begin{scope}
  \node at (.50,1.20) {\(H_1\)};
  \fill[wash] (0,0)--(1,1)--(1,0)--cycle;
  \draw[edge] (0,0)--(1,1)--(1,0);
  \radialaxes[|w|]\originmark
 \end{scope}
 \begin{scope}[xshift=4.06cm]
  \node at (.50,1.20) {\(D_3\)};
  \fill[wash] (0,0)--plot[domain=0:.8,samples=49] (\x,{\x-\x*\x/4})
     --plot[domain=.8:1,samples=25] (\x,{\x*\x})--(1,0)--cycle;
  \draw[guide] (0,0)--(1,1);
  \draw[edge] (0,0)--plot[domain=0:.8,samples=49] (\x,{\x-\x*\x/4})
     --plot[domain=.8:1,samples=25] (\x,{\x*\x})--(1,0);
  \radialaxes[|w|]\originmark
 \end{scope}
 \begin{scope}[xshift=8.12cm]
  \node at (.50,1.20) {\(H_2\)};
  \fill[wash] plot[domain=0:1,samples=70] ({\x*\x},\x)--(1,0)--cycle;
  \draw[edge] plot[domain=0:1,samples=70] ({\x*\x},\x)--(1,0);
  \radialaxes[|w|]\originmark
 \end{scope}
 \begin{scope}[yshift=-3.58cm]
  \fill[wash] (0,0) rectangle (1,1);
  \draw[edge] (0,1)--(1,1)--(1,0);
  \radialaxes[|w/z|]\originmark
  \node at (.50,-.22) {\((4/3,4)\)};
 \end{scope}
 \begin{scope}[xshift=4.06cm,yshift=-3.58cm]
  \fill[wash] (0,0)--(0,1)--(.8,.8)--(1,1)--(1,0)--cycle;
  \draw[guide] (0,1)--(1,1);
  \draw[edge] (0,1)--(.8,.8)--(1,1)--(1,0);
  \radialaxes[|w/z|]\originmark
  \node at (.50,-.22) {\([3/2,3]\)};
 \end{scope}
 \begin{scope}[xshift=8.12cm,yshift=-3.58cm]
  \fill[wash] (0,0)--(1,0)--plot[domain=1:3,samples=75] ({1/(\x*\x)},{\x/3})
      --(0,1)--cycle;
  \draw[edge,->,>=stealth] (1,0)--plot[domain=1:3.10,samples=75] ({1/(\x*\x)},{\x/3});
  \draw[axis] (0,0)--(1.105,0) node[right,inner sep=1pt]{\(r\)};
  \draw[axis] (0,0)--(0,1.105) node[above,inner sep=1pt]{\(|w/z|\)};
  \node[below left,inner sep=1.4pt] at (0,0){\(0\)};
  \draw (1,0)--(1,-.022) node[below,inner sep=1.6pt]{\(1\)};
  \foreach \n in {1,2,3}
    \draw (0,{\n/3})--(-.022,{\n/3}) node[left,inner sep=1.6pt]{\(\n\)};
  \originmark
  \node at (.50,-.22) {\((3/2,3)\)};
 \end{scope}
\end{tikzpicture}
\caption{The upper edges are \(|w|=\varphi(r)\) in the first row
and \(|w/z|=\varphi(r)/r\) in the second. The lower right panel
uses a different vertical scale. The intervals refer to the
domains in the first row.}
\label{fig:comparison}
\end{figure}
\endgroup

How sensitive is the \(L^p\)-boundedness range to a change in
the fibering function? In the case of \(\varphi(r)=r^\alpha\),
\(\alpha>0\), Edholm and McNeal \cite{EM17} showed that the
range is a nondegenerate open interval when \(\alpha\) is rational
and is just \(\{2\}\) when \(\alpha\) is irrational. Thus we can
take an irrational \(\alpha\) as close to \(1\) as we wish and
change the range from \((4/3,4)\) to \(\{2\}\). In doing so,
however, we change the fibering function in every neighborhood
of the origin.

In Question~(7) of the survey paper \cite[\S5]{Z20}, we asked
whether the behavior of \(\varphi\) near zero determines
\(I_{D_\varphi}\). It does determine the integrability of each
Laurent monomial. In our second result we show that we can
reduce \(I_{D_3}\) to \(\{2\}\) by an arbitrarily small increase
in the fibering function, keeping it fixed near both zero and one.

\begin{theorem}\label{th:change}
For each \(0<\delta\le1/20\) there is a continuous, strictly
increasing function \(\widetilde\varphi_\delta\) on \([0,1]\)
such that
\begin{gather*}
 \widetilde\varphi_\delta(r)=\varphi_3(r)
 \quad\text{for } r\in[0,1-4\delta]\cup[1-\delta/2,1],\\
 0\le\widetilde\varphi_\delta(r)-\varphi_3(r)\le2\delta
 \quad\text{for }0\le r\le1.
\end{gather*}
For \(\widetilde{D}_\delta=D_{\widetilde\varphi_\delta}\) we have
\(I_{\widetilde{D}_\delta}=\{2\}\).
\end{theorem}

\begingroup
\setlength{\intextsep}{7pt}\setlength{\captionindent}{22pt}
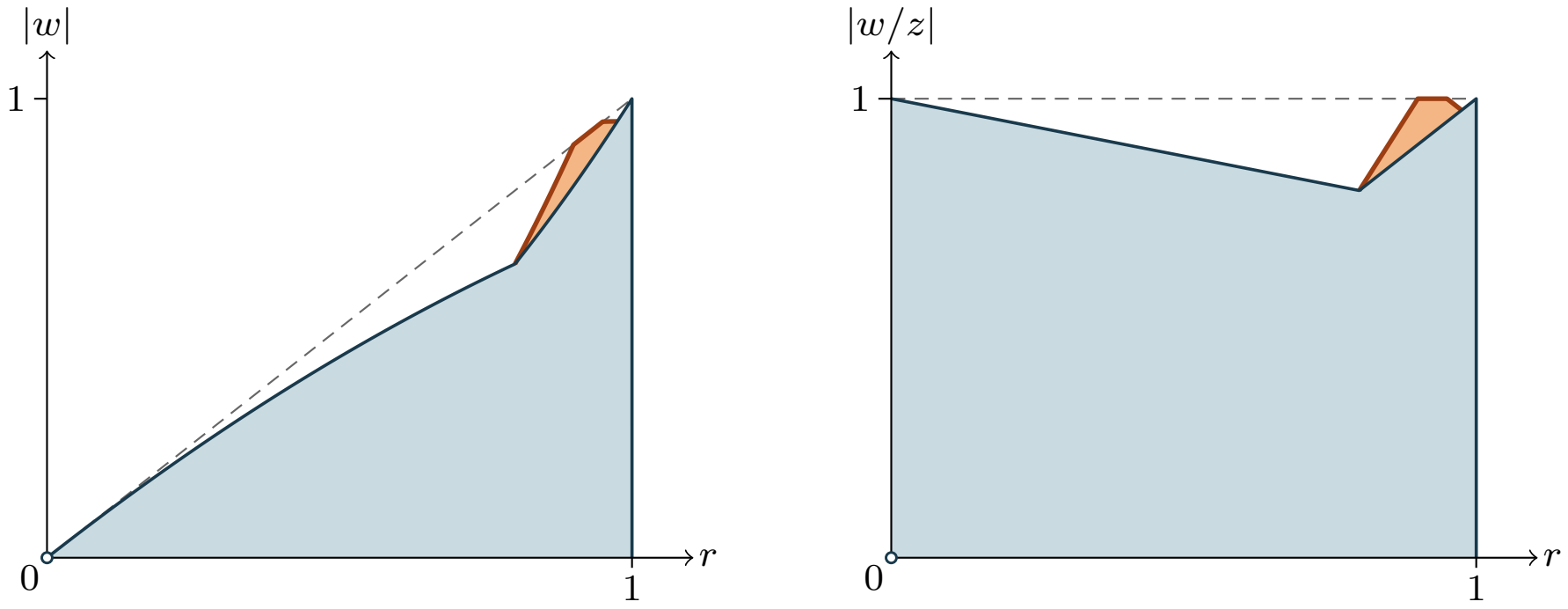
\begin{figure}[H]
\centering
\begin{tikzpicture}[x=4.40cm,y=3.45cm,font=\footnotesize]
 \begin{scope}
  \fill[wash] (0,0)--plot[domain=0:.8,samples=49] (\x,{\x-\x*\x/4})
    --plot[domain=.8:1,samples=25] (\x,{\x*\x})--(1,0)--cycle;
  \draw[guide] (0,0)--(1,1);
  \fill[apricot] (.8,.64)--plot[domain=.8:.9,samples=17] (\x,{\x*(2*\x-.8)})
    --(.95,.95)--plot[domain=.95:.975,samples=9] (\x,{\x*(1.95-\x)})
    --plot[domain=.975:.8,samples=25] (\x,{\x*\x})--cycle;
  \draw[ridge,line width=1pt] (.8,.64)--plot[domain=.8:.9,samples=17]
    (\x,{\x*(2*\x-.8)})--(.95,.95)
    --plot[domain=.95:.975,samples=9] (\x,{\x*(1.95-\x)});
  \draw[edge] (0,0)--plot[domain=0:.8,samples=49] (\x,{\x-\x*\x/4})
    --plot[domain=.8:1,samples=25] (\x,{\x*\x})--(1,0);
  \radialaxes[|w|]\originmark
 \end{scope}
 \begin{scope}[xshift=6.35cm]
  \fill[wash] (0,0)--(0,1)--(.8,.8)--(1,1)--(1,0)--cycle;
  \draw[guide] (0,1)--(1,1);
  \fill[apricot] (.8,.8)--(.9,1)--(.95,1)--(.975,.975)--cycle;
  \draw[ridge,line width=1pt] (.8,.8)--(.9,1)--(.95,1)--(.975,.975);
  \draw[edge] (0,1)--(.8,.8)--(1,1)--(1,0);
  \radialaxes[|w/z|]\originmark
 \end{scope}
\end{tikzpicture}
\caption{The regions in orange show the enlargement of
\(D_3\) to \(\widetilde D_\delta\) for \(\delta=1/20\). On \(9/10\le r\le19/20\)
the new upper edge is \(|w|=r\) at left and \(|w/z|=1\) at right.}
\label{fig:enlargement}
\end{figure}
\endgroup

We now have three domains, \(H_1\), \(D_3\) and \(\widetilde D_\delta\),
with the same Laurent monomials in \(A^p\) for each \(1\le p<\infty\).
How do we distinguish their \(L^p\)-boundedness ranges? Let us
look at the middle panel in the second row of Figure~\ref{fig:comparison}.
For \(D_3\) the upper edge is given by \(\max\{1-r/4,r\}\).
The two branches meet at
\(r=4/5\), and \(|w/z|\) can get arbitrarily close to one only
near the two ends. This suggests considering the monomials
\[
                 m_k(z,w)=\frac1z\left(\frac wz\right)^k .
\]
Each \(m_k\) belongs to \(A^p(D_3)\) for \(2\le p<4\).
Since \(\B_{D_3}m_k=m_k\), testing \eqref{eq:estimate} on
\(m_k\) only tells us that \(C_{p,D_3}\) must be at least one. What happens if we keep
\(m_k\) on \(4/5<|z|<1\) and set it equal to zero elsewhere?

The projection of this function is a constant multiple of
\(m_k\) on all of \(D_3\). The constant is the fraction of the
integral of \(|m_k|^2\) over the part we kept. In
Section~\ref{sec:construction} we show that this fraction tends
to one as \(k\) tends to infinity. For \(3<p<4\), however,
the fraction of the integral of \(|m_k|^p\) over the very same
part tends to zero. Thus the \(L^p\) norm of the projection
divided by that of the input tends to infinity. We formulate
this test in Lemma~\ref{lem:localization}. We prove boundedness
in Section~\ref{sec:kernel}.

In Figure~\ref{fig:enlargement} we have increased \(\varphi_3(r)\)
to \(r\) on a short interval.
Over this interval we again have the full unit disc in the
\(u\) variable. In Section~\ref{sec:change} we apply
Lemma~\ref{lem:localization} to monomials of the form
\(z^\ell(w/z)^N\). We keep the monomial over this short interval
and estimate its projection near \(|z|=1\).

\section{Reinhardt domains and monomials}\label{sec:models}

The domains \eqref{eq:hartogs} are Reinhardt since
rotations in the two variables preserve each domain. The
\emph{radial image} of a Reinhardt domain \(D\subset\C^2\) is
\[
 \radim(D)=\{(|z|,|w|):(z,w)\in D\}.
\]
In the coordinates \(r=|z|\) and \(t=|w|\), the radial image
of \(D_\varphi\) is given by \(0<r<1\) and \(0\le t<\varphi(r)\),
as illustrated in Figures~\ref{fig:comparison} and~\ref{fig:enlargement}.

\subsection{Integrability at the puncture}
For \(\ell\in\mathbb Z\) and \(k=0,1,\ldots\), integration in
the fibers gives
\begin{equation}\label{eq:moments}
 \int_{D_\varphi}\left|\frac{w^k}{z^\ell}\right|^s\dV
 =\frac{4\pi^2}{sk+2}\int_0^1 r^{1-s\ell}\varphi(r)^{sk+2}\,dr,
 \qquad s>0.
\end{equation}
Only the convergence at zero is in question. To see why this
is relevant, let \(m=z^jw^k\in A^2(D_\varphi)\). For a measurable
set \(E\subset(0,1)\) write \(\mathbf1_E\) for the characteristic
function of \(D_\varphi(E)=\{(z,w)\in D_\varphi:|z|\in E\}\).
Let us see what happens when we project \(\mathbf1_E m\).
It is easy to see that
\begin{equation}\label{eq:character}
 \B_{D_\varphi}(\mathbf1_E m)=
             \frac{\norm{\mathbf1_E m}_2^2}{\norm{m}_2^2}\,m.
\end{equation}
Chakrabarti and \c{S}ahuto\u{g}lu \cite[Example~1, (12)]{CS20}
use the same quotient as an eigenvalue of the Toeplitz
operator with symbol \(\mathbf1_U\) when \(U\) is a Reinhardt
subdomain of a complete Reinhardt domain.

Even when \(E\) is a very short interval, holomorphicity tells
us that \(\B_{D_\varphi}(\mathbf1_E m)\) either vanishes
identically or has support throughout \(D_\varphi\).
Why do we recover the same monomial, and how much of it do we recover?
Rotational symmetry answers the first question.
Multiplying \(m\) by \(\mathbf1_E\) leaves its angular frequencies
\((j,k)\) unchanged, and the projection commutes with rotations
in each variable. Expanding first in \(w\) and then in \(z\),
we see that the only possible term is a constant multiple of
\(z^jw^k\). For the second question, write
\(\B_{D_\varphi}(\mathbf1_E m)=c_E(m)m\). By orthogonality,
\[
 c_E(m)\norm{m}_2^2
 =\langle\B_{D_\varphi}(\mathbf1_E m),m\rangle
 =\langle\mathbf1_E m,m\rangle
 =\int_{D_\varphi(E)} |m|^2\dV.
\]
In particular, the coefficient depends on how much of the
integral of \(|m|^2\) we retain, even when we are interested
in an \(L^p\) estimate with \(p\ne2\).

For example, take \(E=(1/2,1)\). Then \(\mathbf1_E m\) is
bounded, even if \(m\) has a pole at \(z=0\), and \(c_E(m)>0\).
Consequently, if \(p\in I_{D_\varphi}\), every monomial in
\(A^2(D_\varphi)\) must also belong to \(A^p(D_\varphi)\).\footnote{We used such a test with
Chakrabarti \cite[proof of Theorem~1.2]{CZ16}. For the term
\(1/z\) in projections of conjugate holomorphic functions,
see also our work with Ravisankar \cite[Example~2.4]{RZ16}.}

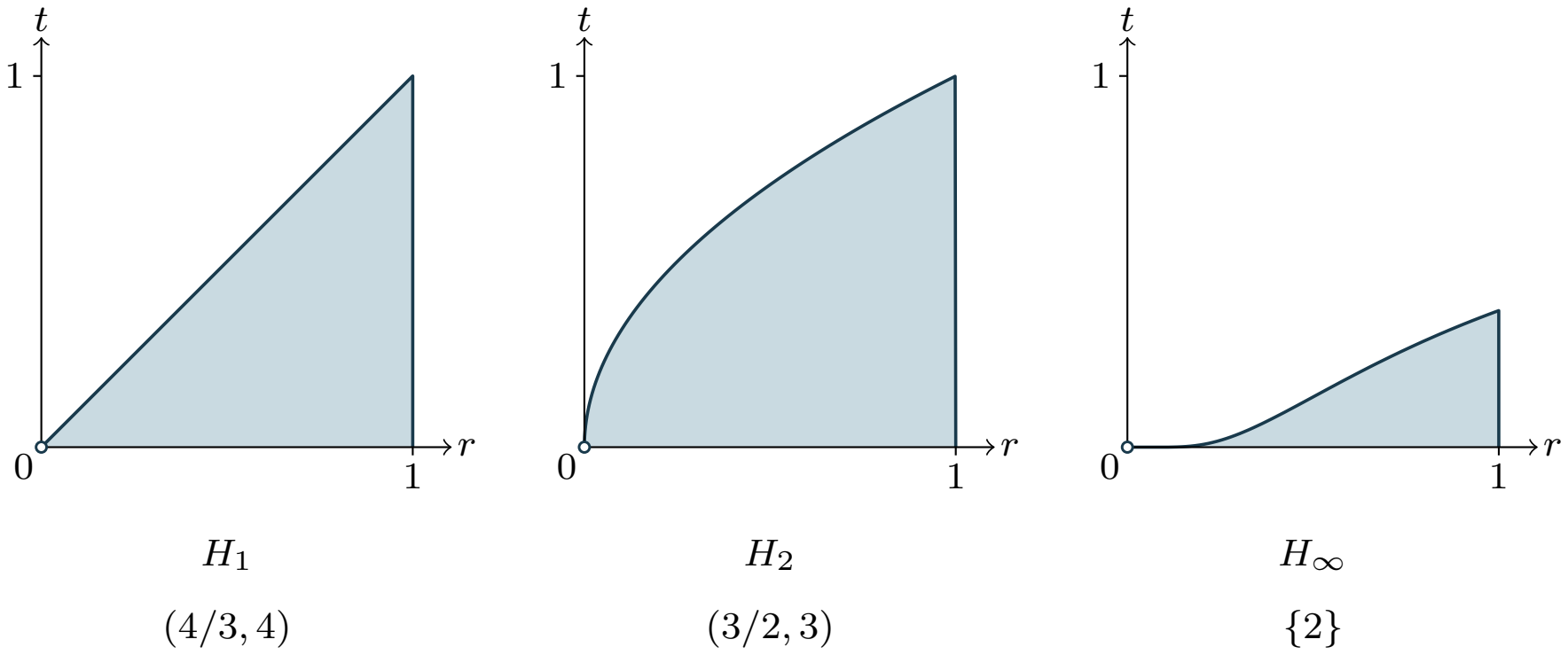
\begin{figure}[!htb]
\centering
\begin{tikzpicture}[x=2.77cm,y=2.77cm,font=\footnotesize]
 \begin{scope}
  \fill[wash] (0,0)--(1,1)--(1,0)--cycle;
  \draw[edge] (0,0)--(1,1)--(1,0);
  \radialaxes\originmark
  \node at (.5,-.29) {\(H_1\)};
  \node at (.5,-.49) {\((4/3,4)\)};
 \end{scope}
 \begin{scope}[xshift=4.05cm]
  \fill[wash] (0,0) plot[domain=0:1,samples=70] ({\x*\x},\x)
               --(1,0)--cycle;
  \draw[edge] plot[domain=0:1,samples=70] ({\x*\x},\x)--(1,0);
  \radialaxes\originmark
  \node at (.5,-.29) {\(H_2\)};
  \node at (.5,-.49) {\((3/2,3)\)};
 \end{scope}
 \begin{scope}[xshift=8.1cm]
  \fill[wash] (0,0)--plot[domain=.05:1,samples=80]
                 (\x,{exp(-1/\x)})--(1,0)--cycle;
  \draw[edge] (0,0)--plot[domain=.05:1,samples=80]
                 (\x,{exp(-1/\x)})--(1,0);
  \radialaxes\originmark
  \node at (.5,-.29) {\(H_\infty\)};
  \node at (.5,-.49) {\(\{2\}\)};
 \end{scope}
\end{tikzpicture}
\caption{Here \(t=|w|\). The fibering functions are \(r,\sqrt r\) and
\(e^{-1/r}\). The intervals below the radial images are the
strong \(L^p\) ranges of the projections.}
\label{fig:previous}
\end{figure}

When \(\varphi(r)=r^\alpha\), \(\alpha>0\), we obtain from
\eqref{eq:moments} that
\begin{equation}\label{eq:powers}
 \frac{w^k}{z^\ell}\in A^s(D_\varphi)
 \quad\Longleftrightarrow\quad s(\ell-\alpha k)<2(1+\alpha).
\end{equation}
Taking \(m=1/z\) gives the two divergent integrals
\(\int_0^1r^{3-p}\,dr\) at \(p=4\) on \(H_1\) and
\(\int_0^1r^{2-p}\,dr\) at \(p=3\) on \(H_2\), up to the factor
\(2\pi^2\).\footnote{On \(H_2\), restriction to functions of \(z\)
gives the weighted projection on \(\punct\) with measure
\(\pi|z|\dA(z)\), by fiber integration and rotation invariance.
Chen \cite[Proposition~3.5(1)]{Chen17} obtains the same interval
for this restriction.}
We can also see from \eqref{eq:powers} why the range reduces
to \(\{2\}\) in the irrational case of \cite{EM17}. Indeed, the
numbers \(\ell-\alpha k\) are then dense in \(\mathbb R\).
Given \(p>2\), choose such a number strictly between
\(2(1+\alpha)/p\) and \(1+\alpha\). The corresponding monomial
belongs to \(A^2\) and fails to belong to \(A^p\).

The last domain in Figure~\ref{fig:previous} illustrates a
different obstruction. On \(H_\infty\), where \(\varphi(r)=e^{-1/r}\),
the factor \(e^{-(sk+2)/r}\) in \eqref{eq:moments} makes the
integral finite for every \(s>0\). Yet \(I_{H_\infty}=\{2\}\).
In our work with Chen \cite[Theorem~1.3]{ChZ16} it was the
behavior of the norms as the powers varied that gave this
conclusion.

\begin{remark}[Oscillating fibers]\label{rem:oscillation}
One can also obtain a closed interval as the \(L^p\)-boundedness
range by introducing infinitely many oscillations of decreasing
amplitude in the fibering function near zero. In fact, before
arriving at the examples in Theorem~\ref{th:main}, we worked out
the details of such a construction and obtained
\(I_{D_\varphi}=[q',q]\) for each \(2<q<4\). The calculations
for the oscillating examples are more tedious. Since the strictly
increasing fibering functions in Theorem~\ref{th:main} give the
same intervals, we omit these calculations in the present note.
\end{remark}

\subsection{A uniform test}
Suppose that the fibering function \(\varphi\) is comparable
to \(r\) near zero. In this case \eqref{eq:moments} reduces to
the convergence of
\(\int_0^{1/2} r^{p(j+k)+3}\,dr\) for \(z^jw^k\). Holomorphy
excludes negative powers of \(w\), since each fiber contains zero.
For \(1\le p<\infty\) we obtain
\begin{equation}\label{eq:indices}
 z^jw^k\in A^p(D_\varphi)
 \quad\Longleftrightarrow\quad k\ge0\ \text{ and }\ p(j+k)+4>0.
\end{equation}
This proves the assertion about \(H_1,D_3,\widetilde{D}_\delta\)
in the introduction. For related questions about the allowable
indices see Bhat and Gehlawat \cite[\S5]{BG26}.

It follows from \eqref{eq:indices} that on all three domains
every \(A^2\) monomial belongs to \(A^p\) for \(2<p<4\).
How, then, can a small change in the fibering function away
from zero affect the \(L^p\) estimates? Notice that in
\eqref{eq:moments} the fibering function occurs to the power
\(sk+2\). Increasing \(\varphi(r)\) by a factor of \(1+\eta\)
multiplies the integrand at \(r\) by \((1+\eta)^{sk+2}\).
For any fixed \(\eta>0\) this factor tends to infinity with \(k\).

To see how this observation can be used, let us go back to
\eqref{eq:character}. So far we have only used the fact that
the coefficient \(c_E(m)\) is positive. We now keep track of
its size.

\begin{lemma}[Localization test]\label{lem:localization}
Suppose that \(p\in I_{D_\varphi}\). Then for every Laurent
monomial \(m\in A^2(D_\varphi)\) and all measurable sets
\(E,F\subset(0,1)\) we have
\begin{equation}\label{eq:localization}
 \frac{\norm{\mathbf1_E m}_2^2}{\norm{m}_2^2}
       \norm{\mathbf1_F m}_p
 \le C_{p,D_\varphi}\norm{\mathbf1_E m}_p ,
\end{equation}
where \(C_{p,D_\varphi}\) is the constant in \eqref{eq:estimate}.
In particular, it is independent of \(m\), \(E\) and \(F\).
\end{lemma}
\begin{proof}
We have already seen that \(m\in A^p(D_\varphi)\). Hence we
can use \(f=\mathbf1_E m\) in \eqref{eq:estimate}. By
\eqref{eq:character} we obtain
\begin{align*}
 c_E(m)\norm{\mathbf1_F m}_p
 &=\norm{\mathbf1_F\B_{D_\varphi}(\mathbf1_E m)}_p\\
 &\le\norm{\B_{D_\varphi}(\mathbf1_E m)}_p\\
 &\le C_{p,D_\varphi}\norm{\mathbf1_E m}_p .
\end{align*}
Substituting the value of \(c_E(m)\) gives \eqref{eq:localization}.
\end{proof}

To see the point of \eqref{eq:localization}, suppose that
\(E\) and \(F\) are disjoint and that half of the integral of
\(|m|^2\) is over \(D_\varphi(E)\). The function we project
vanishes on \(D_\varphi(F)\), yet its projection there is
\(m/2\). Consequently, boundedness on \(L^p\) requires
\[
       \norm{\mathbf1_F m}_p\le 2C_{p,D_\varphi}\norm{\mathbf1_E m}_p .
\]
The same argument works if \(c_E(m)\ge c>0\), with \(1/c\)
in place of \(2\).

To disprove boundedness at a given \(p\), it therefore suffices
to find a sequence of monomials \(m_k\in A^2\cap A^p\) for
which \(c_E(m_k)\) stays bounded away from zero and
\[
             \frac{\norm{\mathbf1_F m_k}_p}
                  {\norm{\mathbf1_E m_k}_p}\longrightarrow\infty .
\]
Each of the norms in this quotient is finite, but no single
constant in \eqref{eq:localization} works for all \(k\).
In Section~\ref{sec:construction} we use this observation for
\(q<p<4\) with \(E\) near one and \(F\) near zero. In
Section~\ref{sec:change} we use it for every \(p>2\), taking
\(E\) to be the interval under the horizontal segment in the
right panel of Figure~\ref{fig:enlargement} and \(F\) an interval near one.

\section{A notch in the radial image}\label{sec:construction}

In the coordinates \((z,u)=(z,w/z)\) the Hartogs triangle
\(H_1\) becomes \(\punct\times\D\). Thus in the \((r,|u|)\)
plane its upper edge is the line \(|u|=1\). We lower this edge
so that \(|u|\) can approach one only as \(r\) approaches zero
or one. For \(\beta=4-q\) put
\begin{equation}\label{eq:h}
 h(r)=\max\{1-r^\beta/4,r\},\qquad \varphi_q(r)=rh(r).
\end{equation}
Let \(a\) be the unique solution of \(a=1-a^\beta/4\) in
\((0,1)\). The first branch of \(h\) decreases to \(a\), and the
second increases to one. On the other hand, the derivative of
\(r-r^{1+\beta}/4\) is \(1-(1+\beta)r^\beta/4>1/4\).
Thus \(\varphi_q\) increases strictly on \([0,1]\).

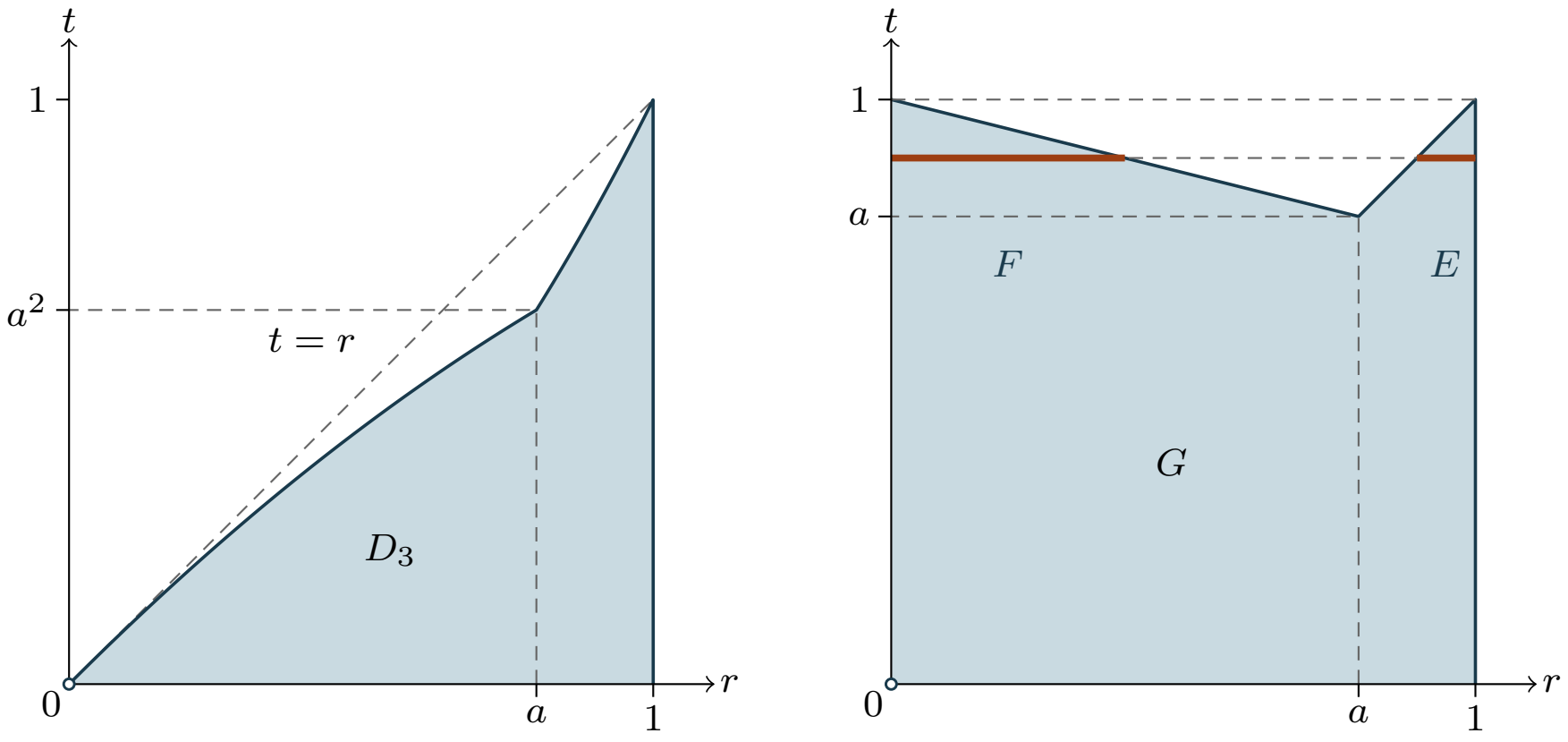
\begin{figure}[!htb]
\centering
\begin{tikzpicture}[x=4.32cm,y=4.32cm,font=\footnotesize]
 \begin{scope}
  \fill[wash] (0,0)--plot[domain=0:.8,samples=65] (\x,{\x-\x*\x/4})
      --plot[domain=.8:1,samples=35] (\x,{\x*\x})--(1,0)--cycle;
  \draw[guide] (0,0)--(1,1);
  \draw[guide] (.8,0)--(.8,.64)--(0,.64);
  \draw[edge] (0,0)--plot[domain=0:.8,samples=65] (\x,{\x-\x*\x/4})
      --plot[domain=.8:1,samples=35] (\x,{\x*\x})--(1,0);
  \radialaxes\originmark
  \draw (.8,0)--(.8,-.022) node[below,inner sep=1.6pt]{\(a\)};
  \draw (0,.64)--(-.022,.64) node[left,inner sep=1.6pt]{\(a^2\)};
  \node at (.55,.23){\(D_3\)};
  \node[anchor=south east] at (.52,.54){\(t=r\)};
 \end{scope}
 \begin{scope}[xshift=6.08cm]
  \fill[wash] (0,0)--(0,1)--(.8,.8)--(1,1)--(1,0)--cycle;
  \draw[edge] (0,1)--(.8,.8)--(1,1)--(1,0);
  \draw[guide] (.8,0)--(.8,.8)--(0,.8);
  \draw[guide] (0,1)--(1,1) (0,.9)--(1,.9);
  \node[ink] at (.20,.72) {\(F\)};
  \node[ink] at (.948,.72) {\(E\)};
  \draw[copper,line width=1.45pt] (0,.9)--(.4,.9) (.9,.9)--(1,.9);
  \radialaxes\originmark
  \draw (.8,0)--(.8,-.022) node[below,inner sep=1.6pt]{\(a\)};
  \draw (0,.8)--(-.022,.8) node[left,inner sep=1.6pt]{\(a\)};
  \node at (.48,.38){\(G\)};
 \end{scope}
\end{tikzpicture}
\caption{At left \(t=|w|\) and the two curves meet at
\((a,a^2)\), where \(a=4/5\). At right \(t=|w/z|\).
The two segments at \(t=9/10\) lie over \(F=(0,a)\)
and \(E=(a,1)\), respectively. They run from \(0\) to \(2/5\)
and from \(9/10\) to \(1\), with endpoints omitted. Both
images exclude \(r=0\).}
\label{fig:first}
\end{figure}

In the new coordinates \(D_q\) becomes
\[
 G=\{(z,u):z\in\punct,\ |u|<h(|z|)\}.
\]
Figure~\ref{fig:first} shows the notch for \(q=3\).
Since \(h\le c<1\) on every fixed compact subinterval of \((0,1)\),
large powers of \(u\) concentrate near the two ends. We take
our input on the right and estimate the output on the left.

For convenience we divide area measure in each variable by
\(\pi\) in this and the next two sections. This normalization
does not affect the projection. We use \(\lesssim\) for an
inequality up to a constant independent of the indices and
variables of integration. Constants may depend on the fixed exponents.

\subsection{Two parts of a monomial norm}
Consider the monomials and their restrictions
\[
 m_k(z,w)=\frac1z\left(\frac wz\right)^k,\qquad
 f_k=\mathbf1_{(a,1)}m_k,\qquad k=0,1,\ldots .
\]
By \eqref{eq:indices} we have \(m_k\in A^2(D_q)\), and
\(|f_k|\le1/a\). For \(2\le p<4\) write \(I_p(k)\) and \(O_p(k)\)
for the contributions to \(\norm{m_k}_p^p\) from \(r<a\) and
\(r>a\), respectively. By \eqref{eq:moments},
\begin{align}
 I_p(k)&=\frac4{pk+2}\int_0^a
     r^{3-p}(1-r^\beta/4)^{pk+2}\,dr,\label{eq:inner}\\
 O_p(k)&=\frac{4(1-a^{pk+6-p})}{(pk+2)(pk+6-p)}
          \asymp (k+1)^{-2}.\label{eq:outer}
\end{align}
In the first integral the important values of \(r\) are of
order \((k+1)^{-1/\beta}\). In fact,
\begin{equation}\label{eq:scale}
 I_p(k)\asymp (k+1)^{-1-(4-p)/\beta}.
\end{equation}
For the upper bound use
\((1-r^\beta/4)^{pk+2}\le e^{-(k+1)r^\beta/2}\)
and dilate. For the lower bound integrate up to
\((a/2)(k+1)^{-1/\beta}\). On this interval the same power
is at least \((1-1/(4(k+1)))^{4(k+1)}\ge(3/4)^4\).

Now we see why we chose \(\beta=4-q\). The powers of \(k+1\)
in \eqref{eq:outer} and \eqref{eq:scale} agree precisely at
\(p=q\). In this case \(3-q=\beta-1\) and direct integration gives
\[
 I_q(k)=\frac{16(1-a^{qk+3})}{\beta(qk+2)(qk+3)}.
\]
For \(q=3\) we have \(I_3(k)=4O_3(k)\). Thus the fraction
\(O_3(k)/(I_3(k)+O_3(k))\) is \(1/5\) for every \(k\).

\subsection{Failure above the endpoint}
Apply Lemma~\ref{lem:localization} with \(E=(a,1)\), \(F=(0,a)\)
and \(m=m_k\). Since \(2/\beta>1\), \eqref{eq:outer} and
\eqref{eq:scale} give
\[
 c_k=c_E(m_k)=\frac{\norm{\mathbf1_E m_k}_2^2}{\norm{m_k}_2^2}
    =\frac{O_2(k)}{I_2(k)+O_2(k)}\longrightarrow1 .
\]
If \(q<p<4\), the ratio of the left hand side of
\eqref{eq:localization} to \(\norm{f_k}_p\) is
\[
 c_k\left(\frac{I_p(k)}{O_p(k)}\right)^{1/p}
 \asymp (k+1)^{(p-q)/(p\beta)}\longrightarrow\infty .
\]
Thus no constant in \eqref{eq:localization} can work for this \(p\).
For \(p\ge4\), \(f_0\) already projects onto a nonzero multiple
of \(1/z\), which is outside \(L^p(D_q)\) by \eqref{eq:indices}.
Thus \(I_{D_q}\subseteq[q',q]\) by duality.

At \(p=q\) the ratio \(I_q(k)/O_q(k)\) stays bounded. This
only tells us that the preceding test gives no obstruction.
To include \(q\) we must estimate the projection on arbitrary
data, with all the angular frequencies present.

\section{Boundedness at the endpoint}\label{sec:kernel}

The substitution \(w=zu\) of \cite[\S4]{CZ16} reduces our
problem to a weighted \(L^q\) estimate for the ordinary
projection \(\B_G\). We decompose
its kernel and estimate the angular convolution using the theorem
of M.~Riesz \cite{Riesz28} and, for the row \(j=0\), summation by parts. This
leaves a positive radial operator, for which the choice
\(\beta=4-q\) gives the crucial bound \(\mu(H_t)\lesssim1-t\)
on the horizontal sections of Figure~\ref{fig:first}.

The mapping \(\Phi(z,u)=(z,zu)\) takes \(G\)
biholomorphically onto \(D_q\), with complex Jacobian determinant
\(z\). Consequently \(Tf(z,u)=zf(z,zu)\) takes \(L^2(D_q)\)
unitarily onto \(L^2(G)\) and carries \(A^2(D_q)\) onto \(A^2(G)\).
In particular,
\begin{equation}\label{eq:transport}
 T\B_{D_q}=\B_G T,\qquad
 \norm{Tf}_{L^q(G,|z|^{2-q}dV)}=\norm{f}_{L^q(D_q)}.
\end{equation}
Thus the weight occurs in the norm alone.

\subsection{The kernel}
An orthogonal basis for \(A^2(G)\) consists of \(z^ju^k\),
\(j,k\ge0\). Indeed the fibers contain \(u=0\) and
\(G\) contains \(\punct\times\{|u|<a\}\), so no Laurent
monomial with a negative exponent belongs to \(A^2(G)\).
For completeness of the Laurent monomials on bounded Reinhardt
domains see \cite[\S3.4]{CEM19}.

Let \(J=j+1,\ N=k+1\) and \(L=J+N\). Integrating first in \(u\)
and using \(h(r)=r\) for \(r>a\), we obtain
\begin{align*}
 m_{jk}=\norm{z^ju^k}_2^2
 &=\frac1N\int_0^1 2r^{2j+1}h(r)^{2N}\,dr
   =\frac1N\left(\frac1L+D_{jk}\right),\\
 D_{jk}&=\int_0^a 2r^{2j+1}\big(h(r)^{2N}-r^{2N}\big)\,dr\ge0 .
\end{align*}
It follows that
\begin{equation}\label{eq:coeff}
 \frac1{m_{jk}}=NL-E_{jk},\qquad
 E_{jk}=\frac{NL^2D_{jk}}{1+LD_{jk}}.
\end{equation}
Writing \(X=z\bar\zeta\) and \(Y=u\bar v\), we can sum the terms
\(NL=JN+N^2\) to obtain
\begin{equation}\label{eq:kernel}
 K_G((z,u),(\zeta,v))=
 \frac1{(1-X)^2(1-Y)^2}
 +\frac{1+Y}{(1-X)(1-Y)^3}
 -\sum_{j,k\ge0}E_{jk}X^jY^k .
\end{equation}
Since \(0\le E_{jk}\le NL\), the series converges absolutely
and uniformly in \((\zeta,v)\in G\) for each fixed \((z,u)\in G\).

\subsection{Integration in the angular variables}
Write \((r,t)=(|z|,|u|)\) and \((s,b)=(|\zeta|,|v|)\).
With these four radii fixed, \eqref{eq:kernel} is a convolution
kernel on \(\mathbb T^2\). We use normalized angular measure.

\begin{lemma}\label{lem:angular}
For \((r,t),(s,b)\in\radim(G)\) the norm of this convolution
on \(L^q(\mathbb T^2)\) is at most
\begin{equation}\label{eq:angular}
 C_q\left(\frac1{(1-rs)(1-tb)}+\frac1{(1-tb)^2}\right).
\end{equation}
\end{lemma}

\begin{proof}
Put \(\rho=rs,\ x=tb\). The first term of \eqref{eq:kernel}
has \(L^1(\mathbb T^2)\) norm
\(1/((1-\rho^2)(1-x^2))\). In the second term the factor
\(1/(1-X)\) acts by the projection onto the nonnegative
frequencies followed by Poisson integration at radius \(\rho\).
By the theorem of M.~Riesz, the projection is bounded on
\(L^q(\mathbb T)\) for \(1<q<\infty\) (see also \cite{HV00}).
Since Poisson integration is a contraction, the bound is
independent of \(\rho\). The other factor
has \(L^1(\mathbb T)\) norm at most \(2/((1-x)(1-x^2))\).
This proves the desired estimates for the first two terms.

For \(j\ge1\) we have \(h(r)\le e^{-r^2/4}\) on \((0,a)\),
since \(\beta<2\). Thus
\[
 D_{jk}\le a^{2(j-1)}\int_0^\infty 2r^3e^{-Nr^2/2}\,dr
          =4a^{2(j-1)}N^{-2}.
\]
By \eqref{eq:coeff} and \(L\le2JN\),
\(E_{jk}\le16J^2a^{2(j-1)}N\). Summing the absolute values
over \(j\ge1,\ k\ge0\) gives a bound by \(C_q/(1-x)^2\).

For \(j=0\) we lose the factor \(r^2\) used above. In fact,
by \eqref{eq:inner} and \eqref{eq:scale},
\(D_{0k}=N I_2(k)-a^{2N+2}/(N+1)\asymp N^{-2/\beta}\).
Since \(\beta<2\), \eqref{eq:coeff} gives
\(E_{0k}\asymp N^{3-2/\beta}\). For \(2<q<3\) this grows
faster than \(N\). To handle all \(q\) we write
\[
                  E_{0k}=(k+1)(k+2)-1/m_{0k}.
\]
Both sequences on the right are nonnegative and increasing,
since \(m_{0k}=\int_G|u|^{2k}\dV\) decreases with \(k\).
Both are bounded above by \((k+1)(k+2)\).

Let \(A_k\) denote either sequence and put \(b_k=A_kx^k\).
Then \(b_k\to0\) and
\begin{align*}
 \sum_{k\ge0}|b_{k+1}-b_k|
 &\le\sum_{k\ge0}(A_{k+1}-A_k)x^{k+1}
          +(1-x)\sum_{k\ge0}A_kx^k\\
 &= 2(1-x)\sum_{k\ge0}A_kx^k-A_0\\
 &\le 2(1-x)\sum_{k\ge0}(k+1)(k+2)x^k
 =\frac4{(1-x)^2}.
\end{align*}
In the second angle the projections \(S_k^+\) onto frequencies
\(0,\ldots,k\) are uniformly bounded on \(L^q(\mathbb T)\)
\cite[Theorem~2.2]{Wei12}. By summation by parts the multiplier
with coefficients \(b_k\) for \(k\ge0\) and zero elsewhere is
\[
                    \sum_{k\ge0}(b_k-b_{k+1})S_k^+ .
\]
The series converges in operator norm and gives the bound
\(C_q/(1-x)^2\). Subtract the two multipliers and average in
the first angular variable to finish the proof.
\end{proof}

\subsection{The radial estimate}
Put \(d\nu(r)=2r\,dr\) and \(d\mu(r)=2r^{3-q}\,dr=2r^{\beta-1}\,dr\).
The measure of the first radius in the kernel integral is
\(\nu\), whereas in the norm in \eqref{eq:transport} it is
\(\mu\). We have \(\nu\le\mu\) and \(\mu(0,1)=2/\beta\).
The horizontal section
of \(\radim(G)\) at height \(t\) is \(H_t=\{0<r<1:h(r)>t\}\). For \(a<t<1\) we have
\[
               H_t=(0,(4(1-t))^{1/\beta})\cup(t,1).
\]
The first interval has \(\mu\)-measure \(8(1-t)/\beta\)
and the second has measure \(2(1-t^\beta)/\beta\).
Since \(0<\beta<2\), we have \(1-t^\beta\le1-t^2\le2(1-t)\).
For \(t\le a\) we use \(\mu(H_t)\le2/\beta\) and \(1-t\ge1-a\).
Thus for all \(0<t<1\)
\begin{equation}\label{eq:sections}
                    \nu(H_t)\le\mu(H_t)\lesssim 1-t.
\end{equation}
Here the choice \(\beta=4-q\) enters a second time. The same
exponent that balances \eqref{eq:outer} and \eqref{eq:scale}
makes the two intervals comparable in \(\mu\)-measure as
\(t\to1\), even when their lengths have different orders.

We recall the elementary estimate for
\[
                   Ag(r)=\int_0^1\frac{g(s)}{1-rs}\,d\nu(s).
\]
This operator maps \(L^q(\nu)\) boundedly into \(L^q(\mu)\)
and hence into \(L^q(\nu)\). Indeed, where either variable
is at most \(1/2\) the kernel is bounded. For \(r,s>1/2\) both measures are
comparable to length. Write \(x=1-r,\ y=1-s\) and use \(1-rs\ge(x+y)/2\).
Set \(F(y)=\mathbf1_{(0,1/2)}(y)|g(1-y)|\) on \((0,1)\) and extend it by zero.
Since \(2s\ge1\) for \(s>1/2\), we have \(\norm{F}_{L^q(dy)}\le\norm{g}_{L^q(\nu)}\).
The substitution \(y=xv\) and Minkowski's inequality give
\[
 \left\|\int_0^\infty\frac{F(y)}{x+y}\,dy\right\|_{L^q(dx)}
 \le \norm{F}_{L^q(dy)}
          \int_0^\infty\frac{v^{-1/q}}{1+v}\,dv.
\]

\begin{proof}[Completion of the proof of Theorem~\ref{th:main}]
Take a bounded function \(f\) of compact support in \(G\) and set
\[
 F(s,b)=\norm{f(se^{i\theta},be^{i\eta})}_{L^q_{\theta,\eta}},
 \qquad U(b)=\left(\int_{H_b} F(s,b)^q\,d\mu(s)\right)^{1/q}.
\]
Define \(F_1(r,t)\) and \(V(t)\) in the same way for \(\B_G f\).
Minkowski's inequality in the angles and Lemma~\ref{lem:angular} give
\[
 F_1(r,t)
 \lesssim\int_0^1\!\int_{H_b}
 \left(\frac1{(1-rs)(1-tb)}+\frac1{(1-tb)^2}\right)
 F(s,b)\,d\nu(s)\,d\nu(b).
\]
Take the \(L^q(H_t,\mu)\) norm in \(r\). For the first term
extend \(F(\cdot,b)\) by zero off \(H_b\) and use the estimate
for \(A\) in the first variable. Since \(\nu\le\mu\), the
contribution is bounded by a constant times \(AU(t)\).

For the second term apply H\"older's inequality on \(H_b\).
The resulting expression is constant in \(r\). Taking its
norm on \(H_t\) and using \eqref{eq:sections} gives the bound
\begin{align*}
 \int_0^1\frac{\mu(H_t)^{1/q}\nu(H_b)^{1/q'}}{(1-tb)^2}
                  U(b)\,d\nu(b)
 &\lesssim\int_0^1\frac{(1-t)^{1/q}(1-b)^{1/q'}}{(1-tb)^2}
                  U(b)\,d\nu(b)\\
 &\le AU(t).
\end{align*}
In the last inequality we used \(1-t,1-b\le1-tb\).
Consequently \(V(t)\lesssim AU(t)\), and one more application
of the estimate for \(A\) gives
\[
 \norm{\B_G f}_{L^q(G,|z|^{2-q}dV)}
 =\norm{V}_{L^q(\nu)}\lesssim\norm{U}_{L^q(\nu)}
 =\norm{f}_{L^q(G,|z|^{2-q}dV)}.
\]
By density this holds on all of \(L^q(G,|z|^{2-q}dV)\), since
convergence in this space implies convergence in \(L^2(G)\)
by finite volume and \(|z|^{2-q}\ge1\). Now \eqref{eq:transport}
gives \(q\in I_{D_q}\). Duality and interpolation on \(D_q\)
give \([q',q]\subseteq I_{D_q}\).
\end{proof}

\section{A plateau away from the puncture}\label{sec:change}

We now fix \(q=3\). The upper edge in the \((r,|u|)\) plane is
\[
 h(r)=\max\{1-r/4,r\},\qquad \varphi_3(r)=rh(r).
\]
The branches meet at \(4/5\). We raise a short interval of the
right branch to height one, as in Figure~\ref{fig:change}.
On this interval it is the quotient \(\widetilde\varphi_\delta(r)/r\)
that is constant. The fibering function itself equals \(r\)
and is strictly increasing. Every horizontal section at
height \(t<1\) now contains the entire interval, and the bound
\eqref{eq:sections} fails.

The failure of \eqref{eq:sections} alone does not imply
unboundedness, as \(H_1\) illustrates. To apply
Lemma~\ref{lem:localization} we use \(u^N\) to compare the
plateau with the right corner and multiply by \(z^\ell\) to
suppress the contribution near the puncture.

\begin{proof}[Proof of Theorem~\ref{th:change}]
Fix \(0<\delta\le1/20\) and set
\[
 r_1=1-4\delta,\quad r_2=1-2\delta,\quad
 r_3=1-\delta,\quad r_4=1-\delta/2.
\]
Then \(4/5\le r_1<r_2<r_3<r_4<1\). Put \(\widetilde\varphi_\delta(r)=rH(r)\),
where
\begin{equation}\label{eq:change}
 H(r)=
 \begin{cases}
 h(r),&0\le r\le r_1\ \text{or}\ r_4\le r\le1,\\
 2r-r_1,&r_1<r<r_2,\\
 1,&r_2\le r\le r_3,\\
 1+r_3-r,&r_3<r<r_4 .
 \end{cases}
\end{equation}
The pieces agree at their endpoints since \(2r_2-r_1=1\) and
\(2r_4=1+r_3\). On the three open intervals where we have changed
the fibering function, the derivatives of \(\widetilde\varphi_\delta\)
are \(4r-r_1,\ 1\) and \(1+r_3-2r\),
respectively. All three are positive. Since \(h(r)=r\) for
\(r_1\le r\le r_4\), we have \(0\le H(r)-h(r)\le2\delta\).
Thus \(\widetilde\varphi_\delta\) has the required properties.
Only the fibers over a compact subinterval of \((0,1)\) have
changed, but their boundary circles lie on the boundary of the
domain in \(\C^2\).

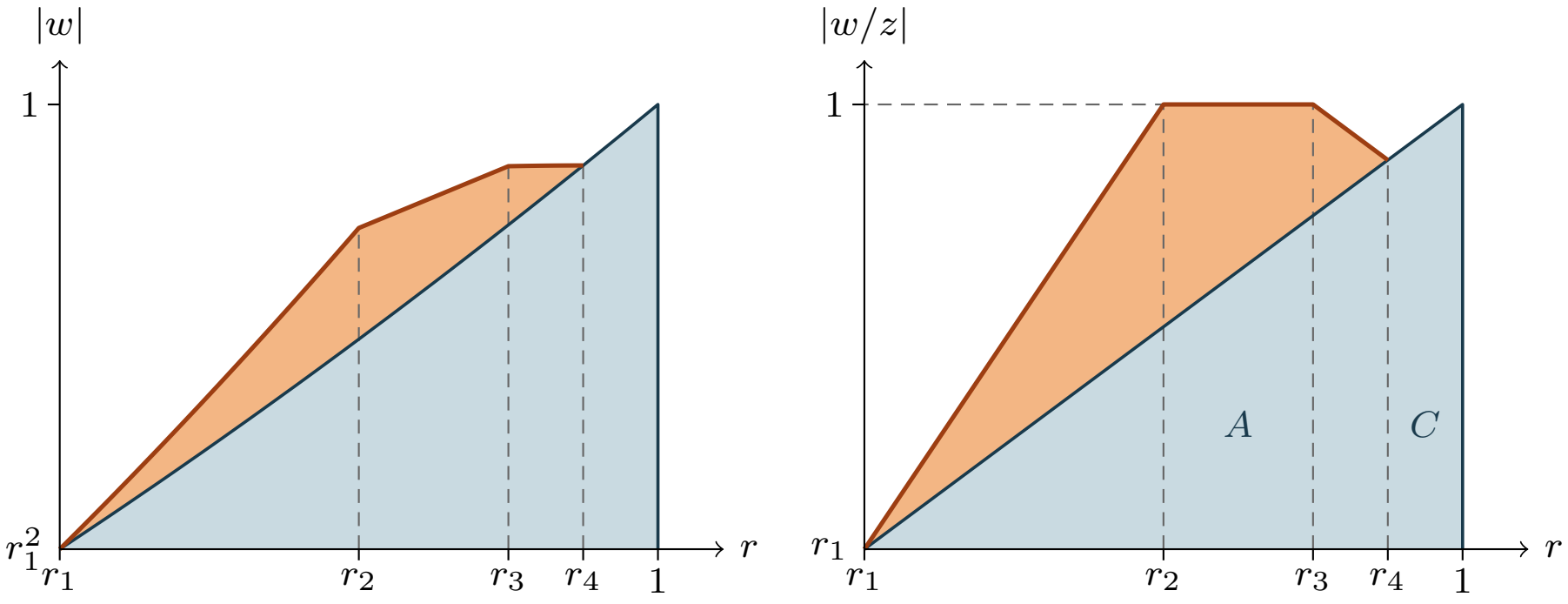
\begin{figure}[!htb]
\centering
\begin{tikzpicture}[x=4.55cm,y=3.38cm,font=\footnotesize,
 declare function={baser(\s)=.8+.2*\s;
 oldr(\s)=(baser(\s)*baser(\s)-.64)/.36;
 newh(\s)=min(1,min(.8+.4*\s,1.15-.2*\s));
 newr(\s)=(baser(\s)*newh(\s)-.64)/.36;}]
 \begin{scope}
  \fill[wash] (0,0)--plot[domain=0:1,samples=65] (\x,{oldr(\x)})--(1,0)--cycle;
  \fill[apricot] (0,0)--plot[domain=0:.875,samples=57] (\x,{newr(\x)})
   --plot[domain=.875:0,samples=57] (\x,{oldr(\x)})--cycle;
  \foreach \xx in {.5,.75,.875}
    \draw[guide] (\xx,0)--(\xx,{newr(\xx)});
  \draw[edge] (0,0)--plot[domain=0:1,samples=65] (\x,{oldr(\x)})--(1,0);
  \draw[ridge,line width=.95pt] (0,0)--plot[domain=0:.875,samples=57] (\x,{newr(\x)});
  \draw[axis] (0,0)--(1.11,0) node[right]{\(r\)};
  \draw[axis] (0,0)--(0,1.1) node[above]{\(|w|\)};
  \foreach \xx/\lab in {0/r_1,.5/r_2,.75/r_3,.875/r_4,1/1}
    \draw (\xx,0)--(\xx,-.025) node[below,inner sep=1.6pt]{\(\lab\)};
  \node[left] at (0,0){\(r_1^2\)};
  \draw (0,1)--(-.02,1) node[left,inner sep=1.6pt]{\(1\)};
 \end{scope}
 \begin{scope}[xshift=6.12cm]
  \fill[wash] (0,0)--(1,1)--(1,0)--cycle;
  \fill[apricot] (0,0)--(.5,1)--(.75,1)--(.875,.875)--cycle;
  \draw[guide] (.5,0)--(.5,1)--(0,1) (.75,0)--(.75,1) (.875,0)--(.875,.875);
  \draw[edge] (0,0)--(1,1)--(1,0);
  \node[ink] at (.625,.28) {\(A\)};
  \node[ink] at (.9375,.28) {\(C\)};
  \draw[ridge,line width=.95pt] (0,0)--(.5,1)--(.75,1)--(.875,.875);
  \draw[axis] (0,0)--(1.11,0) node[right]{\(r\)};
  \draw[axis] (0,0)--(0,1.1) node[above]{\(|w/z|\)};
  \foreach \xx/\lab in {0/r_1,.5/r_2,.75/r_3,.875/r_4,1/1}
    \draw (\xx,0)--(\xx,-.025) node[below,inner sep=1.6pt]{\(\lab\)};
  \node[left] at (0,0){\(r_1\)};
  \draw (0,1)--(-.02,1) node[left,inner sep=1.6pt]{\(1\)};
 \end{scope}
\end{tikzpicture}
\caption{The upper right corner of Figure~\ref{fig:first} for
\(\delta=1/20\). The light orange region is added to each
radial image. On \([r_2,r_3]\) the new upper edge at left is
\(|w|=r\), while at right it is \(|w/z|=1\). We take the
input over \(A\) and measure its projection over \(C\).}
\label{fig:change}
\end{figure}

Let \(\ell,N\) be positive integers and put
\[
 m=z^\ell(w/z)^N,\qquad A=(r_2,r_3),\qquad C=(r_4,1).
\]
We have \(|m|\le |z|^\ell\) on \(\widetilde{D}_\delta\).
In Lemma~\ref{lem:localization} we take \(E=A\) and \(F=C\).
The input is supported over the plateau, and we estimate the
projection over the unchanged part \(C\).

For \(E\subset(0,1)\), integrating in \(w\) gives
\[
 \norm{\mathbf1_E m}_p^p=\frac4{pN+2}J_p(E),\qquad
 J_p(E)=\int_E r^{p\ell+3}H(r)^{pN+2}\,dr.
\]
By \eqref{eq:change}, \(H(r)=1\) on \(A\) and \(H(r)=r\) on \(C\).
Hence
\begin{equation}\label{eq:pair}
 J_p(A)=\frac{r_3^{p\ell+4}-r_2^{p\ell+4}}{p\ell+4},\qquad
 J_p(C)=\frac{1-r_4^{p(\ell+N)+6}}{p(\ell+N)+6}.
\end{equation}
How should we choose \(N\)? We want the two integrals in
\eqref{eq:pair} to be comparable when \(p=2\). The first is
of order \(r_3^{2\ell}/\ell\) and the second of order
\(1/(\ell+N)\). We therefore take
\[
                  N=N_\ell=\left\lceil\ell r_3^{-2\ell}\right\rceil .
\]
Keeping \(\delta\) fixed and letting \(\ell\to\infty\), we have
\(N/\ell\to\infty\) and \(N r_3^{2\ell}/\ell\to1\). Thus
\[
                NJ_2(A)\longrightarrow r_3^4/2,\qquad
                NJ_2(C)\longrightarrow1/2.
\]
There are two other contributions to the square of the norm.
Since \(H\le1\) on \((0,r_2)\) and \(H(r)=1+r_3-r\) on \((r_3,r_4)\),
\begin{align*}
 NJ_2((0,r_2))&\le\frac{N r_2^{2\ell+4}}{2\ell+4}\longrightarrow0,\\
 NJ_2((r_3,r_4))&\le N r_4^{2\ell+3}\int_{r_3}^{r_4}(1+r_3-r)^{2N+2}\,dr
       \le\frac{N r_4^{2\ell+3}}{2N+3}\longrightarrow0.
\end{align*}
Here \(r_2/r_3<1\) and \(r_4<1\). By \eqref{eq:character},
\[
 \B_{\widetilde{D}_\delta}(\mathbf1_A m)=\gamma_\ell m,\qquad
 \gamma_\ell=c_A(m)=\frac{J_2(A)}{J_2((0,1))}
       \longrightarrow\frac{r_3^4}{1+r_3^4}.
\]
In particular the coefficients stay bounded away from zero.

For \(p>2\), \eqref{eq:pair} gives
\[
 \frac{J_p(C)}{J_p(A)}\sim\frac{\ell}{N r_3^{p\ell+4}}
           \sim r_3^{-4}r_3^{-(p-2)\ell}\longrightarrow\infty .
\]
Consequently
\[
 \gamma_\ell\frac{\norm{\mathbf1_C m}_p}{\norm{\mathbf1_A m}_p}
 =\gamma_\ell\left(\frac{J_p(C)}{J_p(A)}\right)^{1/p}
 \longrightarrow\infty ,
\]
contrary to \eqref{eq:localization} if \(p\in I_{\widetilde{D}_\delta}\).
Duality excludes \(1<p<2\) and proves the theorem.
\end{proof}

Why does the same test fail to give this conclusion on
\(D_3\) or on \(H_1\)? Let us keep the same monomial and the
same two intervals. On both \(A\) and \(C\) the quotient
\(\varphi(r)/r\) equals \(r\) for \(D_3\) and one for \(H_1\).
Thus, in computing \(J_s\) on these two domains, we integrate
\(r^{s(\ell+N)+5}\) and \(r^{s\ell+3}\), respectively.
For \(s=2\) and \(s=p\) we obtain
\[
 \frac{\norm{\mathbf1_A m}_s}{\norm{\mathbf1_C m}_s}
 \asymp r_3^d,\qquad
 d=\begin{cases}
 \ell+N & \text{on } D_3,\\
 \ell   & \text{on } H_1.
 \end{cases}
\]
The fraction of \(\norm{m}_2^2\) coming from \(A\) is at most
a constant times \(r_3^{2d}\), while the \(L^p\) norm increases
by a factor of order \(r_3^{-d}\) in passing from \(A\) to \(C\).
Indeed, by \eqref{eq:character}, on either domain \(D\) we have
\[
 \frac{\norm{\mathbf1_C\B_D(\mathbf1_A m)}_p}{\norm{\mathbf1_A m}_p}
 \le \left(\frac{\norm{\mathbf1_A m}_2}{\norm{\mathbf1_C m}_2}\right)^2
     \frac{\norm{\mathbf1_C m}_p}{\norm{\mathbf1_A m}_p}
 \lesssim r_3^d\longrightarrow0.
\]

On \(\widetilde{D}_\delta\) increasing \(N\) decreases \(J_2(C)\)
and leaves \(J_2(A)\) unchanged. We can therefore balance the
two integrals at \(p=2\). Once we have done so, \eqref{eq:pair}
gives, for \(p>2\),
\[
 \frac{J_p(A)}{J_2(A)}\sim\frac2p r_3^{(p-2)\ell},
 \qquad \frac{J_p(C)}{J_2(C)}\sim\frac2p.
\]
The projection coefficient is determined by the square norms
and stays bounded below. Thus the part over \(A\) recovers a
fixed proportion of the monomial even though its \(p\)-th moment
is negligible compared with that over \(C\). Both sets stay
away from the puncture.

\begin{remark}[Compactly supported test functions]\label{rem:compact}
In the proof of Theorem~\ref{th:change} we kept \(m\) on the
entire fiber over each \(z\) with \(|z|\in A\). We can also
carry out the same test with compactly supported functions.
With \(N=N_\ell\) and \(u=w/z\), put
\[
 \rho_\ell=2^{-1/(2N+2)},\qquad
 f_\ell=\mathbf1_A\,\mathbf1_{\{|u|<\rho_\ell\}}\,m .
\]
Since \(H=1\) on \([r_2,r_3]\) and \(\rho_\ell<1\), each
\(f_\ell\) has compact support in \(\widetilde D_\delta\).
On each of these fibers we have kept exactly half of the
integral of \(|m|^2\), since
\[
 \frac{\int_{|u|<\rho_\ell}|u|^{2N}\dA(u)}
      {\int_{|u|<1}|u|^{2N}\dA(u)}
 =\rho_\ell^{2N+2}=\frac12 .
\]
The additional cutoff also preserves both angular frequencies.
Thus the argument for \eqref{eq:character} gives
\(\B_{\widetilde D_\delta}f_\ell=(\gamma_\ell/2)m\) on the
whole domain. Since \(\norm{f_\ell}_p\le\norm{\mathbf1_A m}_p\),
we still have, over the fibers where \(|z|\in C\),
\[
 \frac{\norm{\mathbf1_C\B_{\widetilde D_\delta}f_\ell}_p}
      {\norm{f_\ell}_p}
 \ge \frac{\gamma_\ell}{2}
     \frac{\norm{\mathbf1_C m}_p}{\norm{\mathbf1_A m}_p}
 \longrightarrow\infty
 \qquad (p>2).
\]
Notice that the supports cannot all be contained in a fixed
compact subset of the domain, since \(\rho_\ell\to1\).
\end{remark}

\newpage
\section*{Acknowledgment of AI Assistance}

One of my motivations for undertaking this project was to understand
how the recently available artificial intelligence tools could be
used in mathematical research, particularly in my own field of
several complex variables. I thought it would be interesting to
revisit a problem that I had considered on several occasions over
the years without being able to resolve it.

The investigation began with the question of whether the \(L^p\)
boundedness interval of the Bergman projection necessarily enjoys
an openness property. After exploring several approaches involving
interpolation, kernel estimates and geometric properties of domains,
we turned our attention to Reinhardt domains.

I had previously considered the possibility that a highly oscillatory
fibering function could yield a nondegenerate closed interval of
\(L^p\) boundedness. However, I had not been able to carry out such
a construction. The use of ChatGPT made the calculations involved
in exploring this idea considerably faster and more accessible.

The question of whether the fibering function could be chosen
strictly increasing eventually led to the examples presented in
this paper. ChatGPT played a substantial role in developing these
constructions, carrying out the calculations, and deriving and
checking the estimates. ChatGPT and Codex were also used in
reviewing the literature, preparing the figures and drafting
the manuscript.

I am also considering a Lean formalization of the earlier example
with oscillatory fibers in Remark~\ref{rem:oscillation}, including
the development of the necessary results in several complex
variables in Mathlib.

This has been a particularly interesting experience for me, both
mathematically and in terms of understanding the possibilities
and limitations of these new tools. Given the extent of the
involvement of these tools in this investigation, I do not claim
sole credit for the mathematical ideas and arguments presented
in this paper. I do, however, take full responsibility for its
mathematical content and for any errors that may remain.

I am making this paper available on the arXiv to share these
results with others interested in the subject, as well as with
those who may be interested in exploring similar approaches
to mathematical research.

\newpage
\noindent{\footnotesize When an arXiv version is listed, references
to theorem numbers use that version.}

\end{document}